\documentclass[11pt,reqno]{amsart}

\usepackage{amsmath, amsthm, amssymb}
\usepackage{amsfonts}
\usepackage[ansinew]{inputenc}
\usepackage[dvips]{epsfig}
\usepackage{graphicx}
\usepackage[english]{babel}

\usepackage{cite}
\usepackage{graphicx}
\usepackage{amscd}
\usepackage{xcolor}
\usepackage{bm}
\usepackage{enumerate}

\usepackage{verbatim}
\usepackage{hyperref}
\usepackage{amstext}
\usepackage{latexsym}
\theoremstyle{plain}
\newtheorem{theorem}{Theorem}[section]
\newtheorem{definition}[theorem]{Definition}
\newtheorem{corollary}[theorem]{Corollary}
\newtheorem{proposition}[theorem]{Proposition}
\newtheorem{lemma}[theorem]{Lemma}
\newtheorem{remark}[theorem]{Remark}

\numberwithin{theorem}{section}
\numberwithin{equation}{section}

\newcommand{\average}{{\mathchoice {\kern1ex\vcenter{\hrule height.4pt
width 6pt depth0pt} \kern-9.7pt} {\kern1ex\vcenter{\hrule
height.4pt width 4.3pt depth0pt} \kern-7pt} {} {} }}

\def\R{\mathbb{R}}

\def\div{\text{div}}

\renewcommand{\a }{\alpha }
\renewcommand{\b }{\beta }
\renewcommand{\d}{\delta }

\newcommand{\D }{\Delta }

\newcommand{\e }{\varepsilon }

\newcommand{\G }{\Gamma}
\renewcommand{\l }{\lambda }

\newcommand{\n }{\nabla }
\newcommand{\vp }{\varphi }

\newcommand{\s }{\sigma }

\renewcommand{\t }{\tau }
\newcommand{\z }{\zeta}

\renewcommand{\O }{\Omega }

\newcommand{\ov}{\overline}

\newcommand{\be}{\begin{equation}}
\newcommand{\ee}{\end{equation}}

\newcommand{\de}{\partial}

\newcommand{\ti}{\widetilde}

 \usepackage{mathrsfs}

\newcommand{\N}{\mathbb{N}}

\newcommand{\cD}{{\mathcal D}}

\newcommand{\cH}{{\mathcal H}}

\newcommand{\cO}{{\mathcal O}}

\newcommand{\cS}{{\mathcal S}}

\newcommand{\dist}{{\rm dist}}

\newcommand{\eps}{\varepsilon}

\renewcommand{\epsilon}{\varepsilon}

\newcommand{\RNp}{\R^{N+1}_+}

\newcommand{\Ds}{ (-\D)^s}

\begin{document}
\title[Integral identities for radial fractional Dirichlet eigenvalue problems]{New integral identities for radial fractional Dirichlet eigenvalue problems and applications}

 \author[]
{ Mouhamed Moustapha Fall and Tobias Weth}


\address{${}^1$African Institute for Mathematical Sciences in Senegal (AIMS Senegal), 
KM 2, Route de Joal, B.P. 14 18. Mbour, S\'en\'egal.}
\address{${}^2$Goethe-Universit\"{a}t Frankfurt, Institut f\"{u}r Mathematik. Robert-Mayer-Str. 10, D-60629 Frankfurt, Germany.}

\email{weth@math.uni-frankfurt.de}
\email{mouhamed.m.fall@aims-senegal.org}

 \begin{abstract}
   \noindent 
   In the present paper, we study the fractional Dirichlet eigenvalue problem
   $$
   \Ds u+V u  =\sigma  u  \quad\textrm{ in ${\O}$}, \quad \qquad u \equiv 0 \quad \textrm{on $\R^N \setminus \O$}
   $$
 in a radial bounded domain $\O$. Here $V$ is a mildly regular potential which is nondecreasing in the radial variable. Our first main result yields that all eigenvalues corresponding to radial eigenfunctions are simple. Moreover, in the case of the ball, radial eigenfunctions do not vanish at the origin, while their fractional normal derivatives at the inner boundary do not vanish in the case where $\Omega$ is an annulus. We also show that second radial eigenfunctions change sign precisely once in the radial variable, a result which was open for some time in the case of an annulus. The latter result allows us to resolve the analogue of the Bañuelos-Kulczycki conjecture for the case of the annulus by showing that eigenfunctions corresponding to the second unrestricted Dirichlet eigenvalue $\sigma_2$ are nonradial. As a further application, we consider the geometric maximization problem of maximizing $\sigma_2$ among annular-shaped domains of fixed volume. The main tools of this paper are new integral identities which involve the Caffarelli-Silvestre extensions of radial Dirichlet eigenfunctions.
 \end{abstract}

\maketitle
\setcounter{equation}{0}

\section{Introduction}\label{s:Intro}

The present paper is devoted to the Dirichlet eigenvalue problem 
\begin{align}\label{eq:1.1-Lin}
   \Ds u+V u  =\sigma  u  \quad\textrm{ in ${\O}$}, \quad \qquad u \equiv 0 \quad \textrm{on $\R^N \setminus \O$}
\end{align} 
in a bounded domain $\Omega \subset \R^N$, $N \ge 1$, where $s \in (0,1]$ and $V \in L^\infty(\O)$. Here, for $s \in (0,1)$, the operator $\Ds$ denotes the fractional Laplacian of order $s$, which, under appropriate smoothness and integrability assumptions on the function $w$, is pointwise given by
\begin{equation}
  \label{eq:def-fractional-laplace}
\Ds w (x) = c_{N,s} \lim_{\epsilon\to0^+} \int_{\R^N\setminus
   B_\epsilon(x) }\frac{w(x)-w(y)}{|x-y|^{N+2 s}}  dy \qquad \text{with $c_{N,s}=2^{2s}\pi^{-\frac{N}{2}}s\frac{\Gamma(\frac{N+2s}2)}{\Gamma(1-s)}$.}
\end{equation}
It is, however, convenient to consider (\ref{eq:1.1-Lin}) in weak sense. An eigenfunction $u$ of (\ref{eq:1.1-Lin}) is contained in the Sobolev space
 $$
 \cH^s(\O):= \{w \in H^s(\R^N) \:: \: w \equiv 0 \text{ in $\R^N \setminus \O$} \},
 $$
 and it satisfies
 $$
 [w,v]_s + \int_{\O}V wv\,dx = \s \int_{\O}wv \,dx \qquad \text{for all $v \in \cH^s(\O)$,}
 $$
 where for $s \in (0,1]$ we define, via Fourier transform
\begin{equation}
  \label{eq:fourier-transform-representation}
[v_1,v_2]_s = \int_{\R^N}|\xi|^{2s} \widehat{v_1}(\xi)\widehat{v_2}(\xi)\,d\xi,  
\end{equation}
and also put $[v]_s^2 := [v,v]_s$ in the following. Moreover, we recall that $H^s(\R^N)$ is the usual Sobolev space of functions $w \in L^2(\R^N)$ with $[w]_s^2 < \infty$. If $s \in (0,1)$, then $[\cdot,\dot]_s$ is the bilinear form associated with the fractional Laplacian, which also can be written as 
\begin{equation}
  \label{eq:def-gagliardo-nirenberg-quadratic-form}
[v_1,v_2]_s = c_{N,s} \int_{\R^N \times \R^N}\frac{(v_1(x)-v_1(y))(v_2(x)-v_2(y))}{|x-y|^{N+2s}}dxdy.
\end{equation}
Moreover, for $s =1$ we simply have
$$
[v_1,v_2]_s = \int_{\O}\nabla v_1 \cdot \nabla v_2 \,dx.
$$
It is well known and easy to deduce from the compactness of the embedding $\cH^s(\O) \hookrightarrow L^2(\O)$ that there exists  an increasing sequence of discrete eigenvalues of \eqref{eq:1.1-Lin}, which are given through the min-max characterization
\be \label{eq:sig-kV-intro}
 \s_k=\inf_{\stackrel{\cS\subset \cH^s(B)}{\text{dim}(\cS)=k}}\sup_{w\in \cS\setminus \{0\}}\frac{[w]^2_s+\int_{B}V w^2\,dx }{\|w\|_{L^2(B)}^2}, \qquad  k\geq 1, 
 \ee
Moreover, we have $\s_1 < \s_2$, so $\s_1$ is simple, and the eigenspace corresponding to $\s_1$ is spanned by an up to sign unique $L^2$-normalized function $\phi_1 \in \cH^s(\O)$ which is positive in $\O$.

If $\O$ is a smooth radially symmetric
domain, so it is a ball or an annulus in $\R^N$, and $V \in L^\infty(\O)$ is a radial potential, then we may restrict the eigenvalue problem (\ref{eq:1.1-Lin}) to radial functions. The subset of eigenvalues associated with radial eigenfunctions is again given as an increasing sequence
 $$
 \{\s_k^r\::\: k \in \N\} \subset  \{\s_k\::\: k \in \N\}, 
 $$
which is now given by 
\be \label{eq:sig-kV-intro-radial}
 \s_k^r=\inf_{\stackrel{\cS\subset \cH^s_{rad}(B)}{\text{dim}(\cS)=k}}\sup_{w\in \cS\setminus \{0\}}\frac{[w]^2_s+\int_{B}V w^2\,dx }{\|w\|_{L^2(B)}^2}, \qquad  k\geq 1. 
 \ee
Here $\cH^s_{rad}(B)$ is the closed subspace of radial functions in  $\cH^s(B)$.

From the simplicity of $\s_1$, it is easy to deduce that $\s_1=\s_1^r$, and the associated up to sign unique $L^2$-normalized eigenfunction corresponding to this eigenvalue is radially symmetric.

In the local case $s = 1$ of the classical Dirichlet eigenvalue problem for $-\Delta + V$, it follows from Sturm-Liouville that all radial eigenvalues $\s_k^r$ are simple, and every eigenfunction corresponding to $\s_k^r$ changes sign precisely $k$ times in the radial variable. 

On the other hand, for $s \in (0,1)$, the simplicity of radial Dirichlet eigenvalues $\s_k^r$, $k \ge 2$ is an open problem in general. It has been shown recently in \cite{FW-2024} that, if $\O= B$ is a ball and $V$ is non-decreasing and locally Hölder continuous in $B$, then  $\s_2^r$ is simple as well. Moreover, in the case $V \equiv 0$, the simplicity of   $\s_k(0)$, for all $k\geq 1$ has recently been established in \cite{Djitte-Fall-Weth} both in balls and in annuli, generalizing earlier results in \cite{KKM,K,FGMP}. The proof given in \cite{Djitte-Fall-Weth} is rather simple and relies on the fractional Pohozaev identity of Ros-Oton and Serra \cite{RX-Poh}, but it does not extend to the case of nonzero potentials $V$. Moreover, the proof of the simplicity of $\s_2^r$ in \cite{FW-2024} relies on a combination of rearrangement and topological arguments based on a nodal domain estimate for the Caffarelli-Silvestre extension for second eigenfunctions. This argument does not extend to the case of $\s_k^r$, $k \ge 3$, and it also does not extend to the case of an annulus.   

In the present paper, we establish new integral identities for radial eigenfunctions of (\ref{eq:1.1-Lin}) in the case where $\Omega$ is a ball or $\Omega$ is an annulus, and we apply these identities to show new results on the simplicity of the eigenvalues $\s_k^r$ and oscillation estimates for corresponding eigenfunctions.

The following are our main assumption on the potential $V:\overline{\Omega} \to \R$.
\begin{itemize}
\item[(V1)] $V\in C^\b(\ov \O)$ for some $\b>\max(0,1-2s)$.
\item[(V2)] $V=V(|x|)$ is radial, nondecreasing,  absolutely continuous as a function of the radial variable $|x|$, $x \in \overline{\Omega}$.
\end{itemize} 
We emphazise that assumption (V2) implies that $\de_r V\in L^1(\O_*)$, where 
\begin{equation}
  \label{eq:def-Omega-star}
\O_*:=\{|x|\,:\, x\in \O\}.
\end{equation}
We also note that, if $\Omega$ is an arbitrary bounded domain of class $C^{1,1}$ and $V$ satisfies (V1), then, by elliptic regularity theory for the fractional Laplacian up to the boundary, any solution $u \in \cH^s(\O)$ to \eqref{eq:1.1-Lin} belongs to  $C^s(\R^N)\cap C_{loc}^{2s+\b-\eps}(\O)$ for every $\eps>0$, and $\psi_u:= \frac{u}{\d_\O^s}$  extends to a function in  $C(\ov \O)$ (see Remark~\ref{lem:reg-bdr-ok} below for details). Here and in the following, $\d_\O$ is the (signed) distance function to the boundary, so $\d_\O(x) = \dist(x, \partial \O)$ for $x \in \ov \O$. The restriction of $\psi_u$ to $\partial \O$ is usually called the fractional normal derivative of $u$ on $\partial \Omega$. In the following, if $\Omega$ is radial und $u$ is a radial function, we simply write $\psi_u(r)$ in place of $\psi_u(x)$ if $r=|x|$.  

If follows from the  fractional Hopf lemma (see \cite{FJ-2015}) that eigenfunctions $u$ corresponding to the first eigenvalue $\s_1^r$ satisfy $\psi_u\not=0 $ on $\de \O$, as they are either strictly positive or strictly negative in $\O$. As noted in \cite{Djitte-Fall-Weth}, thanks to the fractional Pohozaev identity, this boundary unique continuation property remains valid for eigenfunctions corresponding to $\sigma_k^r$ for arbitrary $k \in \N$ if $\Omega = B$ and $V \equiv 0$ is constant. Moreover, in the case of an annulus $\Omega = A$ and $V \equiv 0$, the Pohozaev identity still yields the nontriviality of $\psi_u$ for all radial Dirichlet eigenfunctions $u$ on the {\em outer} part of the boundary.   

In the case where $V \not \equiv 0$, very little is known on the nontriviality of $\psi_u$ for (higher) sign-changing Dirichlet eigenfunctions. In fact we are only aware of the recent result in \cite{FW-2024}, where it is shown in the case a the ball $\O= B$ and for non-decreasing radial $V$ that $\psi_u \not =0$ on $\partial \O$ for radial Dirichlet eigenfunctions corresponding to $\s_2^r$.

Our first main result is concerned with $\s_k^r$ for general $k$, and it states as follows. 

\begin{theorem}\label{th:-main}
  Let $\O \subset \R^N$ be a { smooth radial bounded domain}, i.e., a ball or an annulus in $\R^N$, and suppose that $V$ satisfies (V1) and (V2). Then the eigenvalue $\s_k^r$ is simple for every $k \in \N$.
  Moreover, for any corresponding radial eigenfunction $v\in \cH^s(\O)$ we have:
  \begin{itemize}
  \item[(i)] If $\O= B$ and $v(0)=0$, then $v \equiv 0$.
  \item[(ii)] If $\O = A_\rho= \{x \in \R^N\::\rho <|x| <1\}$ for some $\rho \in (0,1)$ and $\psi_v(\rho)=0$, then $v\equiv 0$ in $A_\rho$.
  \end{itemize}  
\end{theorem}

In the classical case $s=1$, these properties are a direct and simple consequence of integration by parts. Indeed, multiplying the equation  $u_{rr}+\frac{N-1}{r}u_r+Vu=0$ on $(0,1)$ with $u_r$ and integrating by parts and using that $u_r(0)=u(1)=0$,  yield 
 \be \label{eq:local-c}
 \frac{1}{2} u_r^2(1)+(N-1)\int_0^1\frac{u_r^2}{r}dr=-\frac{1}{2}\int_0^1u^2 \de_r V\,dr-\frac{1}{2}V(0)u^2(0).
 \ee
From this identity, it is immediate to deduce that $u(0)=0$ implies $u \equiv 0$. Similarly, if we consider the case of an annulus and the boundary condition becomes $u(\rho)=u(1)=0$, we have 
   \be \label{eq:local-c1}
 \frac{1}{2} u_r^2(1)+(N-1)\int_\rho^1\frac{u_r^2}{r}dr=-\frac{1}{2}\int_\rho^1u^2 \de_r V\,dr +\frac{1}{2}u_r^2(\rho),
 \ee
 and therefore $u_r(\rho)=0$ implies $u \equiv 0$. Clearly, in both cases, also ODE uniqueness for initial value problems could be applied to obtain the results. The nonlocal case $s \in (0,1)$ is drastically different, and new tools are needed to prove Theorem~\ref{th:-main}. Our strategy is to prove fractional counterparts of \eqref{eq:local-c} and \eqref{eq:local-c1}, relying on the Caffarelli-Silvestre extension, in Theorem~\ref{lem:proof-main} below. In the case of a similar problem in the entire space $\R^N$, a related strategy has been applied by Frank, Lenzmann and Silvestre  in \cite{FLS} (see also \cite{FL}), who used Hamiltonian estimates and a monotonicity trick from \cite{CS} to obtain a variant of Theorem \ref{th:-main} in $\R^N$. The case of bounded domains presents new challenges, since one has to identify the precise form of boundary terms in the corresponding integral identities while dealing with the weak boundary regularity of solutions of (\ref{eq:1.1-Lin}).

 Clearly, Theorem~\ref{th:-main} implies the simplicity of $\s_k^r$ on $\O= B$ and $\O = A_\rho$. However, in general we do not have precise information on the oscillation of associated eigenfunctions. { In the one-dimensional case where $\O$ is an interval in $\R$ and $V \equiv 0$, it has been proved recently in \cite[Theorem 1.3]{Zhang-2026} by explicit estimates that the $n$-th eigenfunction of (\ref{eq:1.1-Lin}) has precisely $n-1$ interior zeros.} Another exception are eigenfunctions corresponding to $\s_2^r$ in the case where $\O$ is a ball. Indeed, in this case it has been shown in \cite{FW-2024} that, { even under somewhat weaker assumptions than (V1) and (V2),} the (up to sign and normalization unique) second radial Dirichlet eigenfunction changes sign precisely once. The next theorem provides a counterpart of this result for the case of an annulus and $V \equiv 0$.

\begin{theorem}\label{th:oscil-est}
  Let $V \equiv 0$, and let $v $ be  an eigenfunction corresponding to  $\s_2^r(0)$ on $A_\rho= \{x \in \R^N\::\rho <|x| <1\}$ for some $\rho \in (0,1)$. Then $v$ changes sign precisely once in the radial variable on $(\rho,1)$, and we have
  \begin{equation}
    \label{eq:key-inequality-boundary}
  \psi_u(\rho) \psi_u(1)<0.
  \end{equation}
\end{theorem}

Until now, this result was known only in the the asymptotic regime of thin annuli, see \cite{djitte-jarohs}. More precisely, it has been shown in \cite{djitte-jarohs} that there exists $\rho_0 \in (0,1)$ with the property that the assertions of Theorem~\ref{th:oscil-est} hold if $\rho \in (\rho_0,1)$. As noted in \cite[Remarks after Cor. 1.2 and Section 5]{djitte-jarohs}, the inequality (\ref{eq:key-inequality-boundary}) is sufficient to deduce the inequality
\begin{equation}
  \label{eq:s-2-ineq-radial-nonradial}
\s_2<\s_2^r
\end{equation}
which is equivalent to the non-radiality of every eigenfunction corresponding to $\s_2$. In the case of the ball, the inequality (\ref{eq:s-2-ineq-radial-nonradial}) had been conjectured by Ba\~{n}uelos and Kulczycki and had been proved in first in \cite{FFTW} and then independently by \cite{BBDG}. The case of the annulus has remained open so far, with the exception of thin annuli considered in \cite{djitte-jarohs}. However, it has been shown in \cite[Section 5]{djitte-jarohs} that (\ref{eq:key-inequality-boundary}) implies (\ref{eq:s-2-ineq-radial-nonradial}) without any thinness assumption. Hence we readily obtain the following result which resolves the analogue of the Ba\~{n}uelos-Kulczycki conjecture for the case of a general annulus.

\begin{corollary}\label{th:oscil-est-nonrad}
  Let $V \equiv 0$, and let $v$ be  an eigenfunction corresponding to  $\s_2(0)$ on $A_\rho= \{x \in \R^N\::\rho <|x| <1\}$ for some $\rho \in (0,1)$. Then $v$ is a nonradial function. 
\end{corollary}

As a further immediate corollary of Theorem~\ref{th:oscil-est} and \cite[Theorem 1.3]{djitte-jarohs}, we can also get the following result, which solves a geometric optimization problem for $\sigma_2$ within a class of annular-shaped domains. 
\begin{corollary}
\label{cor-djitte-jarohs}  
Let $\tau \in (0, 1)$, let $\Omega_a:= B_1(0)\setminus \overline{B_\tau(a)}$ for $a \in B_{1-\tau}(0)$, and let $\s_2(\Omega_a)$ be the second Dirichlet eigenvalue of $(-\Delta)^s$ on $\Omega_a$. Then we have 
$$
\s_2(\Omega_a) \le \s_2(\Omega_0) \qquad \text{for every $a \in B_{1-\tau}(0)$,}
$$
and equality holds if and only if $a=0$.
\end{corollary}

Up to now, this result was only known for small values of $\tau$, i.e., for thin domains, see \cite[Theorem 1.3]{djitte-jarohs}.\\

The paper is organized as follows. In Section~\ref{s:line-ext}, we recall the definition and relevant properties of the Caffarelli-Silvestre extension, which we shall also call $s$-harmonic extension in this paper. In Section~\ref{sec:integral-identities}, we state and prove our new integral identities and derive a priori estimates for radial eigenfunctions of (\ref{eq:1.1-Lin}) obtained in combination with the fractional Pohozaev identity. These estimates allow us to readily complete the proof of Theorem~\ref{th:-main}, and we believe that they are of independent interest. In Section~\ref{s:Oscil}, we then complete the proof of Theorem~\ref{th:oscil-est} with the help of Theorem~\ref{th:-main} and a continuation argument starting from the local case $s=1$.

\section{Preliminaries on the Caffarelli-Silvestre extension}
\label{s:line-ext}

In this section we collect some preliminary results on the Caffarelli-Silvestre extension.  Let $\R^{N+1}_+=\{(x,t)\in \R^N\times \R\,:\, t>0\}$. For $w\in L^\infty(\R^N)\cap C(\R^N)$, we define 
 $$
 W(x,t)=C_{N,s} t^{2s}\int_{\R^N}\frac{w(y) dy}{(t^2+|x-y|^2)^{\frac{N+2s}{2}}} \qquad\textrm{ with } \qquad \frac{1}{C_{N,s}}={\int_{\R^N}\frac{dy}{(1+|y|^2)^{\frac{N+2s}{2}}}}. 
 $$
Then we have  $W\in C(\ov{\R^{N+1}_+})$ and 
 \begin{align}\label{eq:extens1}
\begin{cases}
\div(t^{1-2s}\n W)= 0& \quad\textrm{ in $\R^{N+1}_+$}\\
\lim_{t\to 0} W(x,t)=w (x)& \quad\textrm{ for  $x\in \R^N$}.
\end{cases}
\end{align}
In this case, we call $W$ the \textit{$s$-harmonic extension} of $w$.   We recall the result of \cite{CaSi} that  if  $w\in H^s(\R^N)$   then,  { for all $\vp\in C^\infty_c(\overline{\R^{N+1}_+})$,}   
\be \label{eq:CS}
\int_{\R^{N+1}_+}t^{1-2s}\n W\cdot \n\vp \, dtdx=a_s[ w ,\vp(\cdot,0)]_s,
\ee
with the explicit constant
\begin{equation}
  \label{eq:def-a-s}
a_s:= \frac{2^{1-2s}\Gamma(1-s)}{\Gamma(s)}  
\end{equation}
{ and $[\cdot, \cdot]_s$ given by (\ref{eq:fourier-transform-representation}) and (\ref{eq:def-gagliardo-nirenberg-quadratic-form}).}

If moreover  $w \in C^{2s+\a}(B)$, for some $\a>0$, then 
$$
-\lim_{t\to  0}t^{1-2s}\de_t W (x,t)=a_s \Ds w(x)\qquad\textrm{ for all $x\in B$,}
$$
where 
$$
\Ds w(x)=c_{N,s}\,p.v. \!\!\int_{\R^N} \frac{w(x)-w(y)}{|x-y|^{N+2s}}\, dy={c_{N,s}}\lim_{\e\to 0}\int_{|x-y|>\e}\frac{w (x) -w(y)}{|x-y|^{N+2s}}\, dy.
 $$

\begin{remark}\label{eq:minextens}
If $w\in H^s(\R^N)$ and $W$ is its $s$-harmonic extension,   then  $\int_{\R^{N+1}_+}|\n W|^2\, dxdt$  is  the minimizer of 
$$
\inf\left\{ \int_{\R^{N+1}_+}|\n U|^2 t^{1-2s}\, dxdt, \,\,  U\in D^{1,2}(\R^{N+1}_+;t^{1-2s}),\,\, U=w \quad \textrm{ on $\R$} \right\},
$$
where  $D^{1,2}(\R^{N+1}_+;t^{1-2s})$ is the completion of $C^\infty(\ov{\R^{N+1}_+})$ with respect to the norm   $$U \mapsto \int_{\R^{N+1}_+}|\n U|^2 t^{1-2s}\, dxdt .$$
\end{remark}
For the following, we also need to introduce the spaces for an open subset $\O$ of $\R^N$, 
$$\cH^s(\O):=\{u\in H^s(\R^N)\,:\,\textrm{ $u=0$ in $\R^N\setminus \O$}  \},$$
and 
$$
D^{1,2}_\O(\RNp;t^{1-2s})=\{U\in D^{1,2}(\RNp;t^{1-2s}) \,:\, U(\cdot,0)=0 \textrm{ on $\R^N\setminus \O$}\}.
$$
We recall the following estimates, which can be found in \cite{CS} and will be used in Section~\ref{sec:integral-identities} below.

\begin{lemma}\label{eq:est-CS-exten}
Let $\O$ be a bounded open set.
Let $v\in C^{\a}_{loc}(\O)\cap \cH^s(\O)\cap C^{s}(\R^N)$,  for some $\a>\max(2,1)$ and $\Ds v\in C(\O) $.  Let  $w$ be the $s$-harmonic extension of $v$.   Then, we have  $w\in C^\a (\ov{\R^{N+1}_+})\cap C^\infty(\R^{N+1}_+)$. Moreover, let
\begin{equation}
  \label{eq:def-signed-distance}
\d_\O:\R^N \to \R,\qquad \d_\O(x)= \dist(x,\R^N \setminus \Omega)-\dist(x,\Omega)  
\end{equation}
be the signed distance function to $\de\O$ and 
$$
Q_\e:=\{(x,t)\in \ov{\R^{N+1}_+} \,:\,   |\d_\O(x)|>\e\}\qquad \text{for $\e>0$.}
$$
Then we have 
\be\label{eq:estw5}
\n_x  w\in C^\a(Q_\e), \qquad t^{1-2s}\de _t  w\in C(Q_\e). 
\ee
In addition,  
\be\label{eq:estw2}
|\n w(x,t)|+ t |\n^2_x w(x,t)|\leq\frac{C   \|v\|_{L^\infty(\R^N)}}{t} \qquad\textrm{ for all $t>0$ and $x\in \R^N$}
\ee
and for $k\in\{0,1,2\}$
\be\label{eq:estw3}
  |\n^k( t^{-2s} w)(x,t)|\leq C  \frac{  \|v\|_{L^1(\O)}}{(1+t+|x|)^{N+2s+k}}  \qquad\textrm{ for $\d_\O(x)\leq -1$ and $t\geq0$.}
\ee
If  $v$ is radial    then $  \n_x w(0,t)=0$ for all $t\geq 0$.
If  moreover $v\in C^{\a}(\R^N)$ then 
   \be\label{eq:estw1}
 \n_x w \in {C^\a (\ov{\R^{N+1}_+})}, \qquad t^{1-2s}\de _t  w\in {C (\ov{\R^{N+1}_+})}.
\ee
Here $C $ is a positive constant depending only on $N$ and $s$.
\end{lemma}

\begin{proof}
  For the   proof  of \eqref{eq:estw5}, \eqref{eq:estw2} and \eqref{eq:estw1},  see \cite[Section 4]{CS}.  Now \eqref{eq:estw3} is a consequence  of the fact $u$  is   supported in $\ov \O$.  By oddness, we have $  \n_x w(0,t)=0$ for all $t\geq 0$.
\end{proof}

\section{Integral identities and the proof of Theorem~\ref{th:-main}}
\label{sec:integral-identities}

The purpose of this section is the proof of Theorem~\ref{lem:proof-main} below, which contains the key integral identities needed in the proof of Theorem~\ref{th:-main}. We need some preliminaries first. 

Throughout the remainder of this section,  we fix $\eta\in C^\infty_c(-2,2)$ with $0 \le \eta \le 1$, $\eta\equiv 1$ on $(-1,1)$ and $\eta'\leq 0$ on $(0,1)$. We define 
\begin{equation}
  \label{eq:def-z}
  \z \in C^\infty(\R),\qquad \z(t)=1-\eta(t).
\end{equation}
Let $\O$ be a bounded open subset of $\R^N$ of class $C^{1,1}$ and
$\d_\O$ be the signed distance function defined in (\ref{eq:def-signed-distance}). 
Moreover, for $k \in \N$, we define the functions\footnote{Even though these functions depend on $\Omega$, we suppress this dependency in our notation}
\begin{equation}
  \label{eq:def-z-k-etc}
  \z_{k}(x)= \z(k \d_\O(x)  ).
\end{equation}
In the following, we consider functions $v \in C^s(\R^N) \cap C^{2s+\eps}_{loc}(\Omega)$ for some $\eps>0$ and their compactly supported approximations $v \z_k$ in $\Omega$. We first note that, by the standard product rule for the fractional Laplacian,  
\be \label{eq:DsUk}
\Ds (v  \z_{k})=v\Ds  \z_{k} +  \z_{k}\Ds v-I(v,  \z_{k})  \qquad \text{in $\R^N$}
\ee
with 
$$
  I(v, \z_{k})(x):= c_{N,s}\int_{\R^N}\frac{(v(x)-v(y))( \z_{k}(x)- \z_{k}(y))}{|x-y|^{N+2s}}\, dy.
  $$
In the case where $v$ solves an equation of the form (\ref{eq:1.1-Lin}), we will need to analyze limiting properties of the sequence of functions 
\be\label{eq:def-g-bndry}
g_{k}:= \n  (v\z_{k})\cdot x \Bigl( v   \Ds \z_{k}  -I(v,  \z_{k})\Bigr) : \R^N \to \R, \qquad k \in \N. 
\ee
In a somewhat different but related setting, such an analysis has been carried out in \cite{DFW}. The following proposition collects some of the estimates and limiting properties obtained in \cite[Section 6]{DFW}.

\begin{proposition}\label{lem:lim-ok}
  Let   $v \in   C^{1}_{loc}(\O) \cap C^s(\R^N)$ with $v=0$ on $\R^N\setminus \O,$  be such that 
\begin{enumerate}
\item[a)] $x\mapsto \psi_v(x):=\frac{v(x)}{\d_\O^s(x)}$ extends to a  function in $C^\b(\overline \O) $ for some $\b>0$,
\item[b)] $\d_\O^{1-\b}\n \psi_v\in L^\infty(\O)$.
\end{enumerate}  
Then the  sequence of functions $g_{k}$ defined in \ref{eq:def-g-bndry}
has the following properties.
\begin{itemize}
\item[(i)] For any compact subset $K \subset \O$, we have $g_k \to 0$ uniformly on $K$.
\item[(ii)] If $\nu$ is the exterior normal of $\de\O$, then  
\be
\label{gk-property-1}
\int_{\O} g_{k}\, dx \to  \frac{\G(1+s)^2}{2}\int_{\de\O }\psi_v^2 \, [x \cdot \nu] \,d\sigma  \qquad \text{as $k \to \infty$.}
\ee
\item[(iii)] There exists $\e'>0$ with the property that for every $x \in \de\O$ we have $x-r\nu(x) \in \Omega$ for $r \in (0,\e')$, and the function $r \mapsto G_k(r,x):=g_{k}(x-r\nu(x))$ satisfies 
  \be
  \label{eq:estg-scake-norm-k}
\frac{1}{k}|G_k(r/k,x)|\leq C\frac{r^{s-1}+r^{s+\b-1}}{1+r^{1+s}}\qquad \text{for $k \in \N$, $0 \le r \le \e' k$,}  
\ee
and 
  \be
  \int_{0}^{k \eps'} \frac{G_k(r/k,x)}{k}dr \to \psi^2_v(x)\, x \cdot \nu(x)\, \frac{\G(1+s)^2}{2} \quad \text{as $k \to \infty$.}  \label{eq:estg-scake-norm-k-lim}
  \ee
\item[(iv)] If  $v\in \cH^s(\O)$, then  letting  $w_k$ and  $w$ be,  respectively,  the $s$-harmonic extensions of  $v\z_{k}$ and $v$, then we have 
\be\label{eq:ext-vzk}
\int_{\R^{N+1}_+} |\n w_k- \n w|^2 t^{1-2s}dxdt\to  0 \qquad\textrm{ 	as $k\to \infty$.}
\ee
\end{itemize}
\end{proposition}

\begin{proof}
  (i) Let $K \subset \O$ be a compact set. As noted in \cite{DFW} in the remarks after Proposition 6.1,  we have
$$
(-\D)^{s} \z_{k}\to 0 \qquad \text{and}\qquad I(u,\z_{k}) \qquad \quad \text{uniformly in $K$.}
$$
Since, moreover, $\n  (v \z_k)$ remains uniformly bounded in $K$, it follows that $g_{k} \to 0$ uniformly on $K$.\\
(ii) The limit \eqref{gk-property-1} is a consequence of \cite[Proposition 2.4 and Remark 2.5]{DFW}. More precisely, applying \cite[Proposition 2.4]{DFW} with the identity vector field $x \mapsto X(x)= x$ gives
  \begin{equation}
\int_{\O} g_{k}\, dx \to \kappa_s \int_{\partial \O}\psi_v^2\:  [x \cdot \nu]\,d\sigma, \label{gk-property-1-1}
  \end{equation}
 with
 $$
 \kappa_s = -\int_{\R}h'(r)(-\Delta)^s h(r)\,dr,\qquad \qquad \text{where}\quad 
h(r)=\max(r,0)^s \z(r).
$$
 Here we note that the sign in (\ref{gk-property-1-1}) differs from \cite[Eq. (6.1)]{DFW} since the interior unit normal is used in \cite{DFW}. Moreover, it has been noted in \cite[Remark 2.5]{DFW} that
 $\kappa_s = \frac{\G(1+s)^2}{2}$ independently of the choice of $\z$. This gives \eqref{gk-property-1}.\\ 
 (iii) The estimate \ref{eq:estg-scake-norm-k}
  follows from \cite[Eqn. (6.10)]{DFW}.\footnote{We note the typo in \cite[Eqn. (6.10)]{DFW}, where the estimate was written for  $\frac{G_k(\theta,r)}{k} $ while it had to be $\frac{|G_k(\theta,r)|}{k} $.}\\
%
Moreover, by \cite[Eqn. (6.53) and (6.54)]{DFW}, applied with the identity vector field $x \mapsto X(x)= x$, we have the pointwise convergence
\begin{equation}
  \label{eq:estg-scake-norm-k-lim-prelim}
 \frac{G_k(r/k,x)}{k} \to - \psi^2_v(x)\: x\cdot \nu(x)\, h'(r)(-\Delta)^s h(r) 
 \quad \text{as $k \to \infty$}
\end{equation}
for every $r>0$, $x \in \de\O$. Here we note again that the interior normal is used in \cite[Eqn. (6.53)]{DFW}. Consequently, by \eqref{eq:estg-scake-norm-k}, (\ref{eq:estg-scake-norm-k-lim-prelim}) and the dominated convergence theorem, we get that
$$ 
\int_{0}^{k \eps'} \frac{|G_k( r/k,x)|}{k}dr  \to - \psi^2_v(x)\: x \cdot \nu(x) \int_{\R} h'(r)(-\Delta)^s h(r)dr = \kappa_s \psi_v^2(\s)\: x \cdot \nu(x)
$$
as $k \to \infty$ for every $x \in \de\O$.  Hence (\ref{eq:estg-scake-norm-k-lim}) follows by recalling that $\kappa_s = \frac{\G(1+s)^2}{2}$.\\
(iv)  By \cite[Lemma 2.2]{DFW}, we have $(v\z_{k})\to v$ in $H^s(\R^N)$ as $k \to \infty$. Hence by \eqref{eq:CS},  $\int_{\R^{N+1}_+} |\n w_k- \n w|^2 t^{1-2s}dxdt=a_s [v\z_{k}-v]^2_{s}\to 0$ as $k\to \infty$. 
\end{proof}

\begin{remark}
  \label{lem:lim-ok-remark}
  In the special case where  $\O$ is a radial bounded domain
  and the function $v$ is radial, the formulas in Proposition~\ref{lem:lim-ok} simplify. Indeed, in this case the functions $\psi_v$ and $g_k$ are radial as well, and we shall write all functions as functions of the radial variable $r \in \overline{\Omega_*}$, i.e., $v=v(r)$, $\psi_v = \psi_v(r)$ and $g_k=g_{k}(r)$, where $\Omega_*$ is given by (\ref{eq:def-Omega-star}).
  
So, for $k \in \N$, $g_k: [0,\infty) \to \R$ is defined by 
\be\label{eq:def-g-bndry-radial}
g_k(r):=  r \partial_r (v \z_{k})\Bigl( v   \Ds \z_{k}  -I(v,\z_{k})\Bigr)(r).
\ee
Moreover, \eqref{eq:estg-scake-norm-k} writes in this case, for some $\e'\in (0,1)$,  as 
  \be
  \label{eq:estg-scake-norm-k-radial}
\frac{1}{k}|g_k(1-r/k)|\leq C\frac{r^{s-1}+r^{s+\b-1}}{1+r^{1+s}}\qquad \text{for $k \in \N$, $0 \le r \le  \e' k$,}  
\ee
and \eqref{eq:estg-scake-norm-k-lim} gives 
  \be
  \int_{0}^{k \eps'} \frac{g_k(1-r/k)}{k}dr \to \psi^2_v(1)\frac{\G(1+s)^2}{2} \quad \text{as $k \to \infty$.} \label{eq:estg-scake-norm-k-lim-radial}
  \ee
In the case where $\Omega = A_\rho= \{x\in \R^N\::\: \rho < |x|<1\}$, 
\eqref{eq:estg-scake-norm-k-radial} and \eqref{eq:estg-scake-norm-k-lim-radial} still hold, while we also have 
  \be
  \label{eq:estg-scake-norm-k-radial-annulus}
\frac{1}{k}|g_k(\rho+r/k)|\leq C\frac{r^{s-1}+r^{s+\b-1}}{1+r^{1+s}}\qquad \text{for $k \in \N$, $0 \le r \le  \e' k$,}  
\ee
and
  \be
  \int_{0}^{k \eps'} \frac{g_k(\rho+r/k)}{k}dr \to - \rho\, \psi^2_v(\rho)\frac{\G(1+s)^2}{2} \quad \text{as $k \to \infty$.} \label{eq:estg-scake-norm-k-lim-radial-annulus}
  \ee
\end{remark}

\begin{remark}\label{lem:reg-bdr-ok}
  Let $\O$ be a bounded open set of class $C^{1,1}$, and let $V$ satisfy (V1). We then have the following regularity properties of a weak solution
  $v\in \cH^s(\O)$ of $\Ds u+V u=0$ in $\O$.
\begin{enumerate}
\item[(i)] $u \in C^s(\R^N)$;
\item[(ii)] $u\in{ C^{2s+\b-\eps}_{loc}(\O)} \subset C^1_{loc}(\O)$ for every $\eps \in (0, \b - \max\{0,1-2s\})$;
\item[(iii)] $\psi_u\in C^\a(\ov\O)$;
\item[(iv)] $\d_\O^{1-\a}\n \psi_u\in L^\infty(\O)$.
\end{enumerate}  
Here $\alpha>0$ depends only on $N,s$ and $\beta$. To see these properties, we first note that $u \in L^\infty(\O)$ by standard $L^p$-regularity (or $\delta$-decomposition arguments, see e.g. \cite[Theorem 1.3]{KJW}). Then (i)-(iii) follow from the fractional regularity theory up to the boundary as developed by Ros-Oton and Serra, see e.g. \cite{RS16a}.
Finally, the gradient estimate up to the boundary given in (iv) has been derived in \cite{FJ-2019}.
\end{remark}

The following key integral identities are the main tools in the proof of Theorem \ref{th:-main}. The identity \eqref{eq:ident-nonloc-c} below can be seen as a  nonlocal version of  \eqref{eq:local-c}.  

\begin{theorem}\label{lem:proof-main}
Let $\Omega \subset \R^N$ be a radial bounded domain, let $V$ satisfy (V1) and (V2), and let $v=v(|x|)\in \cH^s(\O)$ be a solution to $\Ds v+V v=0$ in $\O$.   Let $w=w(|x|,t)$ be the $s$-harmonic extension of $v$.    If $\O=B$  then 
\begin{align}\label{eq:ident-nonloc-c}
& \frac{1}{2} \int_0^\infty t^{1-2s}(\de_t w)^2(0,t) dt+(N-1)\int_0^\infty  \int_0^\infty t^{1-2s} \frac{(\de_rw)^2}{r} (r,t) dt  dr  +\frac{a_s}{2}\psi_v^2(1){\G(1+s)^2}\nonumber\\
&=- \frac{a_s}{2} \int_0^1 V'(r)      v^2(r)  dr  -\frac{a_s}{2} V(0) v^2(0).
\end{align}
If $\O=\{x\in \R^N\,:\,  \rho<|x|<1\}$, for some $\rho\in (0,1)$, then 
\begin{align}\label{eq:ident-nonloc-c-annul}
& \frac{1}{2} \int_0^\infty t^{1-2s}(\de_t w)^2(0,t) dt+(N-1)\int_0^\infty  \int_0^\infty t^{1-2s} \frac{(\de_rw)^2}{r} (r,t) dt  dr  +\frac{a_s}{2}\psi_v^2(1){\G(1+s)^2}\nonumber\\
&=- \frac{a_s}{2} \int_0^1 V'(r)      v^2(r)  dr  +  \frac{a_s}{2} \psi_v^2(\rho){\G(1+s)^2}.
\end{align}
\end{theorem}

\begin{proof} 
Thanks to Remark~\ref{lem:reg-bdr-ok}, we have that $v$  satisfies the hypothesis in Proposition \ref{lem:lim-ok}. 
In view of \eqref{eq:DsUk},  we have  
$$
\Ds (v \z_k)+ (v \z_k) V=v \Ds \z_k   -I(v, \z_k)=: h_k \qquad \text{in $\R^N$},
$$
where $\z_k$ is given by \eqref{eq:def-z-k-etc} and we note that $h_k\in C(\R^N)$. 
We let $w_k$ denote the $s$-harmonic extension of $v \z_k$, which, by the radiality of $v \zeta_k$, we can write as a function $w_k=w_k(|x|,t)$.  By \eqref{eq:CS} and using polar coordinates, we have 
 \begin{align}\label{ext-rad-mono}
\begin{cases}
\de_{rr}w_k+\frac{N-1}{r}\de_r w_k + t^{2s-1}\de_t(t^{1-2s}  \de_t w_k)(r,t)= 0& \quad\textrm{ for $r \in \Omega_*$, $t>0$,}\\
\lim \limits_{t\to 0^+} t^{1-2s} \partial_t w_k(r,t)=a(s)\Bigl(V(r)   w_k(r,0) -h_k(r) \Bigr) & \quad\textrm{ for $r\in \Omega_*$,}\\
w_k(r,0)=0& \quad\textrm{ for $r \in [0,\infty) \setminus \overline{\Omega_*}$.}
\end{cases}
\end{align}
We now start with the proof of (\ref{eq:ident-nonloc-c}) in the case where $\Omega=B$ and therefore $\Omega_*= [0,1)$, and we fix $\d\in (0,1)$. We wish to multiply the first line in \eqref{ext-rad-mono} by $t^{1-2s}\de _r w_k$ and integrate over $(\d,\infty)\times (0,\infty)$. Using the estimates in Lemma \ref{eq:est-CS-exten}, the second line of \eqref{ext-rad-mono} and the fact that $w_k(0,\cdot)$ is supported in $[0,1)$, we first see via integration by parts that 
\begin{align*}
  &\int_\d^\infty\int_0^\infty \de_r w_k \de_t (t^{1-2s}  \de_t w_k)dt dr\\
  &= -\int_\d^\infty \Bigl(\lim_{t \to 0^+} t^{1-2s}\de_t w_k(r,t)\Bigr)  \de_r w_k(r,0) dr
    - \int_\d^\infty\int_0^\infty  t^{1-2s}  \de_t w_k \de_t \de_r w_k dtdr\\
  &=-{a_s}\int_\d^\infty \Bigl(V(r)w_k(r,0)-h(r)\Bigr)\de_r w_k(r,0) dr
    - \frac{1}{2}\int_0^\infty  \int_\d^\infty  t^{1-2s}  \de_r \bigl(\de_t w_k\bigr)^2 dr dt\\
  &= -{a_s}\int_\d^1 \Bigl(V(r)w_k(r,0)-h(r)\Bigr)\de_r w_k(r,0) dr
    + \frac{1}{2}\int_0^\infty  t^{1-2s} \bigl(\de_t w_k\bigr)^2(\delta,t) dt.
\end{align*}
We thus find that 
\begin{align*}
  0&=  \int_0^\infty \int_{\delta}^\infty \de_r w_k \de_{rr}w_kdr dt +
     (N-1)\int_\d^\infty r^{-1} \int_0^\infty t^{1-2s} (\de_r w_k)^2 (r,t) dt  dr\\
  &+
\int_\d^\infty\int_0^\infty \de_r w_k \de_t (t^{1-2s}  \de_t w_k)dt dr\\     
   &=-\frac{1}{2} \int_0^\infty t^{1-2s} (\de _r w_k)^2(\d,t)dt + \frac{1}{2}\int_0^\infty  t^{1-2s} \bigl(\de_t w_k\bigr)^2(\delta,t) dt\\
  &+ (N-1)\int_\d^\infty r^{-1} \int_0^\infty t^{1-2s} (\de_r w_k)^2 (r,t) dt  dr
  -{a_s}\int_\d^1 \Bigl(V(r)w_k(r,0)-h(r)\Bigr)\de_r w_k(r,0) dr,
\end{align*}
where
$$
\int_\d^1 \Bigl(V(r)w_k(r,0)-h(r)\Bigr)\de_r w_k(r,0) dr= -\frac{1}{2}\Bigl(V(\delta)w_k^2(\delta,0)+\int_\d^1 V'(r)w_k^2(r,0)dr\Bigr) - \int_{\delta}^1 \frac{g_k(r)}{r}\,dr 
$$
with $g_k$ given by \eqref{eq:def-g-bndry-radial}, which can be rewritten as $g_k(r)=r  \de_r w_k(r,0) h(r).$ Here we used the assumption that $V$ is absolutely continuous as a function of $r \in [0,1]$. We thus conclude that
\begin{align}
&   \frac{1}{2} \int_0^\infty t^{1-2s}(\de_t w_k)^2(\d,t) dt+(N-1)\int_\d^\infty r^{-1} \int_0^\infty t^{1-2s} (\de_r w_k)^2 (r,t) dt  dr +a_s\int_\d^1\frac{g_k(r)}{r}dr \nonumber \\
&=\frac{1}{2} \int_0^\infty t^{1-2s} (\de _r w_k)^2(\d,t)dt -\frac{a_s}{2} \int_\d^1 V'(r)    w_k^2(r)  dr-\frac{a_s}{2}V(\d) w_k^2(\d,0). \label{eq:integHpr}
\end{align}
For all $\d\in ( 0, 1-\e' )$, we write
\be  \label{eq:Gk-lim01}
\int_\d^1\frac{g_k(r)}{r} dr=  \int_\d^{1-\e'}\frac{g_k(r)}{r} dr+  \int_{1-\e'}^1\frac{g_k(r)}{r} dr,
\ee
where $\e'$ is given by  \eqref{eq:estg-scake-norm-k-radial}. 
By a change of variables, we have  
\be \label{eq:Gk-lim00}
 \int_{1-\e'}^1\frac{g_k(r)}{r} dr=  \int_0^{k\e'}{\frac{1}{k}g_k(1-r/k)} \frac{1}{1-r/k}dr \to  \psi_v^2(1)\frac{\G(1+s)^2}{2}\qquad\textrm{ as $k\to \infty$.}
\ee
Indeed, the convergence in \eqref{eq:Gk-lim00} follows from \eqref{eq:estg-scake-norm-k-radial}, \eqref{eq:estg-scake-norm-k-lim-radial} and the dominated convergence theorem.  Now 
Proposition \ref{lem:lim-ok}$(i)$ implies that $\int_\d^{1-\e'}\frac{g_k(r)}{r} dr\to 0$ as $k\to \infty$.  From this,  \eqref{eq:Gk-lim01} and \eqref{eq:Gk-lim00},  we get 
\be  \label{eq:Gk-lim}
\int_\d^1\frac{g_k(r)}{r} dr  \to  \psi_v^2(1)\frac{\G(1+s)^2}{2}\qquad\textrm{ as $k\to \infty$ and for all $\d\in (0,1-\e')$.}
\ee
Next, we note that, by \eqref{eq:ext-vzk}, we may pass to a subsequence with the property that 
\be\label{eq:est1}
 \int_0^\infty t^{1-2s} (\de _r w_k)^2(\d,t)dt \to   \int_0^\infty t^{1-2s} (\de _r w)^2(\d,t)dt 
\ee
and 
\be\label{eq:est2}
 \int_0^\infty t^{1-2s} (\de _t w_k)^2(\d,t)dt \to   \int_0^\infty t^{1-2s} (\de _t w)^2(\d,t)dt
\ee
as $k \to \infty$ for almost every $\d\in (0,1)$. Moreover, we have
\begin{align}
  &\int_\d^\infty \int_0^\infty t^{1-2s} \Bigl(\de_rw_k)^2-(\de_r w)^2\Bigr) dt  dr
  = \int_\d^\infty \int_0^\infty t^{1-2s} \Bigl(\de_r w_k-\de_r w \Bigr)\Bigl(
    \de_r w_k+\de_r w\Bigr) dt  dr \nonumber\\
  &\le \Bigl( \int_\d^\infty \int_0^\infty t^{1-2s} \bigl(\de_r(w_k- w) \bigr)^2 dt  dr \Bigr)^{1/2}
    \Bigl( \int_\d^\infty \int_0^\infty t^{1-2s} \bigl(\de_r(w_k+w)
    \bigr)^2 dt  dr \Bigr)^{1/2} \nonumber\\
&\le \delta^{1-N} \Bigl( \int_{\R^{N+1}_+} t^{1-2s} |\nabla (w_k-w)|^2 dx dt \Bigr)^{1/2}\Bigl( \int_{\R^{N+1}_+} t^{1-2s} |\nabla (w_k+w)|^2 dx dt \Bigr)^{1/2} \to 0 \label{eq:est4}
  \end{align}
as $k \to \infty$ by \eqref{eq:ext-vzk} and thus
\be \label{eq:est4}
\int_\d^\infty \int_0^\infty t^{1-2s} (\de_r w_k)^2 (r,t) dt  dr \to \int_\d^\infty \int_0^\infty t^{1-2s} (\de_r w)^2 (r,t) dt  dr \quad \text{as $k \to \infty$.}
\ee
Using that $V'\geq 0$  and $0\leq \z_k\leq \z_{k+1}$,    by the monotone   convergence theorem, we have 
$$
  \int_\d^1 V'(r)    \z_k^2(r) v^2(r)dr \to \int_\d^1 V'(r)      v^2(r)dr \qquad\textrm{as $k\to \infty$.}
$$
Combining this with \eqref{eq:integHpr}, \eqref{eq:Gk-lim}, \eqref{eq:est1}, \eqref{eq:est2} and \eqref{eq:est4}, we see that, for almost every $ \d\in (0,1-\e')$,
\begin{align}\label{eq:near-ok}
-\frac{1}{2} \int_0^\infty t^{1-2s} &(\de _r w)^2(\d,t)dt + \frac{1}{2} \int_0^\infty t^{1-2s}(\de_t w)^2(\d,t) dt  \nonumber\\
&+(N-1)\int_\d^\infty r^{-1} \int_0^\infty t^{1-2s} (\de_rw)^2 (r,t) dt  dr+ a_s\psi_v^2(1)\frac{\G(1+s)^2}{2} \\ 
&=-\frac{a_s}{2} \int_\d^1 V'(r)      v^2(r)  dr-\frac{a_s}{2}V(\d) v^2(\d).  \nonumber
\end{align}
By Lemma \ref{eq:est-CS-exten},  the maps 
$$
r\mapsto  \int_0^\infty t^{1-2s} (\de _r w)^2(r,t)dt  \qquad\textrm{ and} \qquad  r\mapsto  \int_0^\infty t^{1-2s} (\de _t w)^2(r,t)dt 
$$
are continuous at $r=0$ and   $\int_0^\infty t^{1-2s} (\de _r w)^2(0,t)dt=0$, since $\de_r w(0,\cdot) \equiv 0$.  On the other hand by   the monotone convergence theorem
$$
\lim_{\d\searrow 0}\int_\d^\infty r^{-1} \int_0^\infty t^{1-2s} (\de_rw)^2 (r,t) dt  dr= \int_0^\infty r^{-1} \int_0^\infty t^{1-2s} (\de_rw)^2 (r,t) dt  dr
$$
and 
$$
\lim_{\d\searrow 0} \int_\d^1 V'(r)      v^2(r)dr=  \int_0^1 V'(r)      v^2(r)dr.
 $$
 From these and  \eqref{eq:near-ok},   we  get \eqref{eq:ident-nonloc-c}.\\

 Next we consider the case where $\Omega = A_\rho = \{x \in \R^N\::\: \rho < |x|<1\}$ and prove (\ref{eq:ident-nonloc-c-annul}). By completely the same argument as in the case $\Omega = B$, fixing $\delta \in (0,\rho)$, we obtain
\begin{align}
&   \frac{1}{2} \int_0^\infty t^{1-2s}(\de_t w_k)^2(\d,t) dt+(N-1)\int_\d^\infty r^{-1} \int_0^\infty t^{1-2s} (\de_r w_k)^2 (r,t) dt  dr +a_s\int_\rho^1\frac{g_k(r)}{r}dr \nonumber \\
&=\frac{1}{2} \int_0^\infty t^{1-2s} (\de _r w_k)^2(\d,t)dt -\frac{a_s}{2} \int_\rho^1 V'(r)    w_k^2(r,0)  dr \label{eq:integHpr-annulus}
\end{align}
in place of \eqref{eq:integHpr}. Here we used the fact that $w_k(\cdot,0)$ is supported in $(\rho,1)$ in the present case, which implies, in particular, that $w_k(\delta,0)=0$. Moreover, we can write 
\be  \label{eq:Gk-lim01-annulus}
\int_\rho^1\frac{g_k(r)}{r} dr=  \int_\rho^{\rho+\e'}\frac{g_k(r)}{r} dr+ \int_{\rho+\e'}^{1-\e'}\frac{g_k(r)}{r}dr + \int_{1-\e'}^1\frac{g_k(r)}{r} dr,
\ee
where $\e'$ is given by  \eqref{eq:estg-scake-norm-k-radial}. Proposition \ref{lem:lim-ok}$(i)$ then implies that $\int_{\rho+e'}^{1-\e'}\frac{g_k(r)}{r} dr\to 0$ as $k\to \infty$, while \eqref{eq:estg-scake-norm-k-radial}, \eqref{eq:estg-scake-norm-k-lim-radial} and the dominated convergence theorem still give \eqref{eq:Gk-lim00} even though the functions $g_k$ have changed while passing from $\Omega =B$ to $\Omega=A_{\rho}$. Moreover, by a change of variables, \eqref{eq:estg-scake-norm-k-radial-annulus}, \eqref{eq:estg-scake-norm-k-lim-radial-annulus} and the dominated convergence theorem, we also have  
\be \label{eq:Gk-lim00-annulus}
\int_\rho^{\rho+\e'}\frac{g_k(r)}{r} dr =  \int_0^{k\e'}{\frac{1}{k}g_k(\rho+r/k)} \frac{1}{\rho+r/k}dr \to  - \psi_v^2(\rho)\frac{\G(1+s)^2}{2}\qquad\textrm{ as $k\to \infty$.}
\ee
Consequently,
\be  \label{eq:Gk-lim-annulus}
\int_\rho^1\frac{g_k(r)}{r} dr \to  \frac{\G(1+s)^2}{2}\Bigl( \psi_v^2(1)- \psi_v^2(\rho)\Bigr) \qquad\textrm{ as $k\to \infty$.}
\ee
Inserting \eqref{eq:Gk-lim-annulus} in (\ref{eq:integHpr-annulus}) and passing to the limit $k \to \infty$ as in the case $\Omega=B$, we therefore arrive at
\begin{align}\label{eq:near-ok-annulus}
&-\frac{1}{2} \int_0^\infty t^{1-2s} (\de _r w)^2(\d,t)dt + \frac{1}{2} \int_0^\infty t^{1-2s}(\de_t w)^2(\d,t) dt  \nonumber\\
&+(N-1)\int_\d^\infty r^{-1} \int_0^\infty t^{1-2s} (\de_rw)^2 (r,t) dt  dr+ a_s\frac{\G(1+s)^2}{2}\Bigl(\psi_v^2(1)-\psi_v^2(\rho)\Bigr)\\ 
&=-\frac{a_s}{2} \int_\rho^1 V'(r)      v^2(r)  dr  \nonumber
\end{align}
in place of (\ref{eq:near-ok}). By the same argument as in the case $\Omega=B$, we may then pass to the limit $\delta \to 0^+$ and obtain (\ref{eq:ident-nonloc-c-annul}). The proof is thus finished.
\end{proof}

In the following, we wish to derive a priori estimates for solutions of $-\Delta u + V u=0$ by combining the integral identities derived in Theorem~\ref{lem:proof-main} with the following special case of the fractional Pohozaev identity from \cite{RX-Poh}.

\begin{theorem}(see \cite[Prop. 1.6]{RX-Poh}) \label{th:RX-Poh}
Let  $N\geq 1$ and $s\in (0,1)$.  Let $\O$ be a bounded open set of class $C^{1,1}$ and $V\in C^\b(\ov\O) $ with $\b>(1-2s)_+$, be weakly differentiable on $\R^N$ { with $\nabla V \in L^1(\O)$.}  
Let $u\in \cH^s_0(\O)$ satisfy 
 $$
 \Ds u+Vu=0\qquad\textrm{  in $\O$.   }
 $$
 Then 
 \begin{equation}
   \label{eq:Poh}
\frac{ 1}{2} \int_{\O}x\cdot \n V(x)   u^2(x)\, dx + \frac{\G(s+1)^2}{2} \int_{\de\O} \psi_u^2  [x\cdot \nu]\, d\s=s [u]_s^2,
 \end{equation}
where, as before, $\nu$ is the exterior normal of $\de\O$ and $\psi_u=\frac{u}{\d_\O^s}$.
\end{theorem}

\begin{proof}
  By \cite[Prop. 1.6]{RX-Poh}), we have
  \begin{align}
  \int_{\Omega} \Bigl((x \cdot \nabla u)+ \frac{N}{2}u\Bigr)(-\Delta)^s u \,dx 
    &= s \int_{\Omega}u (-\Delta)^s u \,dx - \frac{\G(s+1)^2}{2} \int_{\de\O} \psi_u^2  [x\cdot \nu]\, d\s \nonumber \\
   &= s [u]_s^2 - \frac{\G(s+1)^2}{2} \int_{\de\O} \psi_u^2  [x\cdot \nu]\, d\s. 
     \label{poh-proof-1}
  \end{align}
  Since $(-\Delta)^s u = -Vu$, we can rewrite the left hand side of this equality, using integration by parts, as
  $$
-  \int_{\Omega} \Bigl((x \cdot \nabla u)u + \frac{N}{2}u^2\Bigr)V(x) dx=
 - \frac{1}{2}\int_{\Omega}{\rm div } (u^2 x) V(x) dx= \frac{ 1}{2} \int_{\O}x\cdot \n V(x)   u^2(x)\, dx.
  $$
  Combining this with (\ref{poh-proof-1}), we obtain (\ref{eq:Poh}).
\end{proof}

 A combination of this result with \eqref{eq:ident-nonloc-c} gives the following key estimate.
\begin{theorem} \label{lem:combin-Poh-Hamilt}
Let $N\geq 1$, $s\in (0,1)$, $\Omega=B$, and let $V$ satisfy (V1) and (V2).
Moreover, let $u=u(|x|)\in \cH^{s}_0(B)$ satisfy
$$
\Ds u+Vu=0 \quad\textrm{ in $B$.}   
$$
Then 
\begin{equation}
\label{eq:lem:combin-Poh-Hamilt}  
\frac{2s}{|S^{N-1}|}\, [u]_s^2\leq -V(0) u^2(0).
\end{equation}
\end{theorem}
\begin{proof}
 We let $w$ be the $s$-harmonic extension of $u$.  In view of \eqref{eq:ident-nonloc-c},   we have
\begin{align}\label{eq:vbbogphhhh}
 &  \int_0^\infty t^{1-2s}(\de_t w)^2(0,t)\, dt+ {a_s} V(0) u^2(0)+ a_s\G(1+s)^2\psi_u^2(1) \\
   &=-2(N-1)\int_0^\infty \frac{1}{r} \int_{0}^\infty t^{1-2s} {(\de_r w)^2(r,t)} \, dtdr- a_s\int_0^1u^2(r) V'(r)\, dr.\nonumber
\end{align}
From  Theorem \ref{th:RX-Poh}, we get 
   $$
\frac{ 1}{2} \int_{0}^1 V'(r)   u^2(r)r^{N}\, dr+ \frac{\G(1+s)^2}{2}  \psi_u^2(1)=\frac{s}{|S^{N-1}|} [u]_s^2.
$$
Multiplying this with $2a_s$ and inserting it in  \eqref{eq:vbbogphhhh}, we obtain
\begin{equation}\label{eq:vbnphhYYYTdd45}
\begin{aligned}
   \int_0^\infty &t^{1-2s}(\de_t w)^2(0,t)\, dt+ {2(N-1)}\int_0^\infty{r^{-1}}\int_{0}^\infty t^{1-2s} {(\de_r w)^2(r,t)} \, dt dr +\frac{2s a_s}{|S^{N-1}|} [u]_s^2\\
   &=-{a_s} V(0) u^2(0)  -a_s \int_{0}^1 V'(r)   u^2(r)\, dr+a_s \int_{0}^1 V'(r)   u^2(r)r^{N}\, dr.
\end{aligned}
\end{equation}
Since 
$$
-  \int_{0}^1 V'(r)   u^2(r)\, dr+  \int_{0}^1 V'(r)   u^2(r)r^{N}\, dr\leq 0.
$$
by (V2) and the first two terms in \eqref{eq:vbnphhYYYTdd45} are nonnegative, we get (\ref{eq:lem:combin-Poh-Hamilt}).
\end{proof}

In the case of the annulus, we get the following estimate by combining (\ref{eq:ident-nonloc-c-annul}) with Theorem~\ref{th:RX-Poh}.

   \begin{theorem} \label{lem:combin-Poh-Hamilt-annulus}
 Let $N\geq 1$, $s,\rho\in (0,1)$ and $A_\rho=\{x\in \R^N\,:\, \rho<|x|<1\},$ and let $V$ satisfy (V1) and (V2).
Moreover,  let   $u=u(|x|)\in \cH^{s}_0(A_\rho)$  satisfy 
$$
\Ds u+Vu=0 \quad\textrm{ in $A_\rho$.}   
$$
Then
\begin{equation}
  \label{eq:lem:combin-Poh-Hamilt-annulus}
 \frac{2s}{|S^{N-1}|} [u]_s^2\leq   (1-\rho^{N} ) { \G(s+1)^2} \psi_u^2(\rho).
\end{equation}
 \end{theorem}
 
 \begin{proof}
 We let $w$ be the $s$-harmonic extension of $u$.  Recall from  \eqref{eq:ident-nonloc-c-annul}     that
\begin{align}\label{eq:vfffffffffpp}
&   \int_0^\infty t^{1-2s}(\de_t w)^2(0,t)\, dt-\G(s+1)^2 a_s \psi_u^2(\rho) + \G(s+1)^2 a_s \psi_u^2(1)\\
   &=-2(N-1)  \int_0^\infty \frac{1}{r}\int_{0}^\infty t^{1-2s} {(\de_r w)^2(r,t)} \, dt  \,     dr- a_s\int_0^1  u^2(r)V'(r)\, dr.\nonumber
\end{align}
   By Theorem \ref{th:RX-Poh}, 
   $$
\frac{ 1}{2} \int_{0}^1 V'(r)   u^2(r)r^{N}\, dr-\frac{\G(s+1)^2}{2}\rho^{N}  \psi_u^2(\rho)+ \frac{\G(s+1)^2}{2}  \psi_u^2(1)=\frac{s}{|S^{N-1}|} [u]_s^2.
$$
From this,  \eqref{eq:vfffffffffpp} and the fact that $V'\geq 0$ by (V2), we deduce that
\begin{align*}
   \int_0^\infty &t^{1-2s}(\de_t w)^2(0,t)\, dt-{(1-\rho^{N} ) \G(s+1)^2 a_s}  \psi_u^2(\rho)+\frac{2s a_s}{|S^{N-1}|} [u]_s^2\\
   &=  \int_0^\infty h(r )\,     dr+a_s \int_{0}^1 V'(r)   u^2(r)r^{N}\, dr\\
   &\leq - a_s \int_{\rho}^1 V'(r)   u^2(r)\, dr  + a_s \int_{\rho}^1 V'(r)   u^2(r)r^{N}\, dr\leq 0.
\end{align*}
It thus follows that
 $$
 \frac{2sa_s}{|S^{N-1}|} [u]_s^2\leq {(1-\rho^{N})  \G(s+1)^2 a_s}    \psi_u^2(\rho),
 $$
 as claimed in~(\ref{eq:lem:combin-Poh-Hamilt-annulus}).
\end{proof}

Now Theorem~\ref{th:-main} follows rather immediately from Theorems~\ref{lem:combin-Poh-Hamilt} and Theorem  \ref{lem:combin-Poh-Hamilt-annulus}.
 
\begin{proof}[Proof of Theorem \ref{th:-main}]
  We first assume that $\O = B$ is a ball, and we prove $(i)$.
Let $v\in \cH^s(B)$ be a radial eigenfunction associated with the eigenvalue $\s_k^r$ for some $k \in \N$. Replacing $V$ with $V- \s_k^r$, we then have $(-\Delta)^sv + Vv = 0$ in $B$, and $V$ still satisfies (V1) and (V2). Hence Theorem~\ref{lem:combin-Poh-Hamilt} applies to $v$,  and we immediately deduce from (\ref{eq:lem:combin-Poh-Hamilt}) that $v(0)=0$ implies that $v\equiv 0$ in $B$. \\
The proof of  $(ii)$ is similar. Now we apply Theorem~\ref{lem:combin-Poh-Hamilt-annulus} and use (\ref{eq:lem:combin-Poh-Hamilt-annulus}) to deduce that $\psi_v(\rho)=0$ implies $v \equiv 0$ in $A_\rho$. 
\end{proof}
 
%
 %
%
%
%
%
\section{Second eigenfunctions of the fractional Dirichlet Laplacian in the annulus}\label{s:Oscil}

In this section, we complete the proof of Theorem~\ref{th:oscil-est}. Throughout this section, we assume that $\O = A_\rho = \{x \in \R^N\::\: \rho < |x| < 1\}$ for some fixed $\rho \in (0,1)$, and we consider the eigenvalue problem 

\begin{align}\label{eq:1.1-Lin-annulus-V=0}
\Ds u  =\mu  u  \quad\textrm{ in ${\O}$}, \qquad \textrm{$u\in \cH^s(\O)$, $\;\mu\in \R$}
\end{align} 
for $s \in (0,1]$.


By Remark~\ref{lem:reg-bdr-ok},  $w_i\in C^s(\R^N)$ and $\psi_{w_i}\in C([\rho,1])$ for $i=1,2$, where  recall our notation that for a radial function $v: A_\rho\to \R$, 
$$
\psi_v(|x|):=\frac{v(x)}{(\min(1-|x|,|x|-\rho))^s} \qquad\textrm{ for all $x\in A_\rho$.}
$$

\begin{definition}
\label{def-nodal-domain-extension}  
Let $W \in C(\overline{\R^{N+1}_+})$, and suppose that $W$ is radial in the $x$-variable. We call a subset 
$\cO \subset \overline{\R_+ \times \R_+}$ a radial nodal domain of $W$ if $\cO$ is a connected component of the set $\{(r,t) \in \overline{\R_+ \times \R_+}\::\: \text{$r = |x|$ for some $(x,t) \in \overline{\R^{N+1}_+}$ with $W(x,t) \not = 0$}\}$.
\end{definition}

We first note the following result which follows by the same argument as in \cite[Prop. 5.2]{FLS}, see also \cite[Lemma 2.5]{FW-2024}.

\begin{lemma}
  \label{lem-nod-dom-simple}
  Let $w_2 \in \cH^s_{rad}(A_\rho)$ be an eigenfunction of (\ref{eq:1.1-Lin}) corresponding to the eigenvalue $\s_2=\s_2(V)$, and let $W_2$ be its $s$-harmonic extension. Then $W_2$ has precisely two radial nodal domains, and the sets $\{(x,t) \in \overline{\R^{N+1}_+}\::\: \pm W_2(x,t)>0\}$ intersect the set $A_\rho \times \{0\}$. 
\end{lemma}

We also recall the following definition.

\begin{definition}\label{def:change-sign}
  Let  $L\geq 1$ and $R> \rho\geq 0$ be an integer  and let $w \in C(B_R\setminus \ov{B_\rho})$ be radial, i.e., $w(x)=\ti w(|x|)$ with some $\ti w\in C(\rho,R)$.    We say that $w$ changes sign at least $L$ times in the radial variable if there exists  $y_i \in (\rho,R)$, for $i=0,\dots, L$ with $y_0<y_1< \dots <y_{L}$ and such that $\ti w(y_i)\ti w(y_{i+1})<0$ for $i=0\dots, L-1$. \\
We also say $w$ changes sign precisely $L$ times in the radial variable if $L$ is the largest number with this property.
\end{definition}

\begin{lemma}
  \label{lem-nod-dom-simple-corollary}
  Let $s \in (0,1]$, $V \equiv 0$, and let $w_2 \in \cH^s_{rad}(A_\rho)$ be a radial  eigenfunction of    (\ref{eq:1.1-Lin}) on $\O = A_\rho$ corresponding to the eigenvalue $\s_2^r$. Then we have:
  \begin{itemize}
  \item[(i)]   $w_2$ changes sign at most twice in the radial variable.  
  \item[(ii)] $\psi_{w_2}(\rho) \psi_{w_2}(1) \not = 0$.
  \item[(iii)] $w_2$ changes sign precisely once in the radial variable if and only if $\psi_{w_2}(\rho) \psi_{w_2}(1)<  0$. 
  \end{itemize}
  Moreover, the properties in (iii) hold in case $s=1$.
\end{lemma}

\begin{proof}
We first consider the case $s=1$, and we note that, by classical Sturm-Liouville theory, $w_2$ changes sign precisely once in the radial variable. Moreover, since $\psi_{w_2}$ coincides, up to sign, with the outer normal derivative $\frac{\partial w_2}{\partial \nu}$ at $|x|= \rho$ and $|x|=1$, the classical Hopf Lemma implies that $\psi_{w_2}(\rho) \psi_{w_2}(1)< 0$. So we may consider $s \in (0,1)$ in the following.  

Now (i) is a rather direct consequence of Lemma~\ref{lem-nod-dom-simple} and a basic topological intersection property of continuous curves in the half plane, see e.g. \cite[Proof of Theorem 3.1]{FL}. A similar argument has already been used in \cite[p. 554-556]{GPW}.

To see (ii), we note that Theorem~\ref{th:-main} yields $\psi_{w_2}(\rho) \not = 0$, while the Theorem \ref{th:RX-Poh} gives $\psi_{w_2}(1) \not =0$ due to our assumption\footnote{This is the only place where the assumption $V \equiv 0$ enters.} $V \equiv 0$.\\
(iii) is a direct consequence of (i) and (ii).    
\end{proof}

Similarly as in \cite{FW-2024}, we may now use a continuation argument to complete the proof of Theorem~\ref{th:oscil-est}.

\begin{proof}[Proof of Theorem~\ref{th:oscil-est}(completed)]
In the following, we write $\s_k^r(s)$ in place of $\s_k^r$ for the second radial Dirichlet eigenvalue of (\ref{eq:1.1-Lin-annulus-V=0}). We recall the variational characterization of $\s_{2}^r(s)$ from \eqref{eq:sig-kV-intro} with $V=0$, i.e., 
\be \label{eq:sig-kV-intro-V-0}
\s_{2}^r(s)=\inf_{\stackrel{\cS\subset \cH^s_{rad}(A_\rho)}{\text{dim}(\cS)=2}}\sup_{w\in \cS\setminus \{0\}}\frac{[w]^2_s}{\|w\|_{L^2(A_\rho)}^2}.
 \ee
 We claim that
 \begin{equation}
   \label{eq:uniform-boundedness-lambda-2}
\s_{2}^r(s)\leq C(N) \qquad \text{for all $s \in (0,1]$ with a constant $C(N)>0$.}  \end{equation}
To see this, we choose an arbitrary two-dimensional subspace $\cS$ of radial functions in $C^\infty_c(A_\rho)$, and we consider the compact subset $\widetilde \cS:= \{\vp \in \cS\::\: \|\vp\|_{L^2(A_\rho)}=1\}$. From \ref{eq:sig-kV-intro-V-0}, we then deduce that 
$$
\s_2^r(s) \leq \sup_{\vp \in \widetilde \cS} [\vp]_s^2 = \sup_{\vp \in \widetilde \cS} \int_{\R^N}|\xi|^{2s}|\widehat\vp|^2d\xi \leq \sup_{\vp \in \widetilde \cS} \int_{\R^N}(1+|\xi|)^{2}|\widehat\vp|^2d\xi = \sup_{\vp \in \widetilde \cS} \|\vp\|_{H^1(B)}^2=: C(N)
$$
for all $s \in (0,1]$, so (\ref{eq:uniform-boundedness-lambda-2}) is proved. 

Next, we let $\s_1^r(s)$ be the first radial eigenvalue of the Dirichlet fractional Laplacian and $\vp_{1,s}\in \cH^s(B)$ be the corresponding positive eigenfunctions, normalized such that
  \begin{equation}
    \label{eq:normalization-L-infty}
   \|\vp_{1,s}\|_{L^\infty(A_\rho)}=1 \qquad \text{for $s \in (0,1]$.} 
  \end{equation}
Since $\Ds \vp_{1,s}=\s_1^r(s) \vp_{1,s}$ in $A_\rho$ and $0 \le \s_1^r(s) \le \s_2^r(s)\le C(N)$, we may apply\cite[Theorem 1.3]{RS-Duke} to see that, for all $s_0\in (0,1)$, there exists $C=C(N,s_0)>0$ such that   
\be \label{eq:unif-est-eigffu-1}
\|\vp_{1,s}\|_{C^{s}(\ov {A_\rho})} \leq  C  \qquad\textrm{ for all $s\in [s_0,1)$.}
\ee
Hence, if ${s_*} \in (0,1]$ and $(s_n)_n \subset (0,1)$ is a sequence with $s_n\to {s_*}$, then, up to passing to a subsequence, we have $\l_{1,s_n} \to \lambda_*$ and $\vp_{1,s_n} \to {v_*}$ in $C(\ov {A_\rho})$ for some function ${v_*} \in C(\ov {A_\rho})$ satisfying $\|{v_*}\|_{L^\infty(A_\rho)}=1$.  Moreover, identifying ${v_*}$ with its trivial extension to all of $\R^N$, we have $(-\D)^{{s_*}} {v_*}=\l_{*} {v_*}$ in $\cD'(A_\rho)$. Since $\vp_{1,s_n} \to {v_*}$ in $L^1(\R^N)$, we have $\widehat{\vp_{1,s_n}} \to \widehat{{v_*}}$ pointwise on $\R^N$ and therefore, by Fatou's lemma and (\ref{eq:fourier-transform-representation}), 
\begin{align*}
[{v_*}]_{{s_*}}^2 = \int_{\R^N}|\xi|^{2s}|\widehat{{v_*}}(\xi)|^2d\xi &\le  \liminf_{n \to \infty}\int_{\R^N}|\xi|^{2s_n}|\widehat{\vp_{1,s_n}}(\xi)|^2d\xi = \liminf_{n \to \infty} [\vp_{1,s_n}]_{s_n}^2 \\
&\le \liminf_{n \to \infty} \l_{1,s_n}\|\vp_{1,s_n}\|_{L^2(A_\rho)}^2 \le C(N)|A_\rho|.
\end{align*}
We stress that this not only holds for ${s_*}<1$ but also in the case ${s_*} = 1$ in which we have
$$
[{v_*}]_{{s_*}}^2 = \int_{A_\rho}|\nabla {v_*}|^2\,dx.
$$
Hence ${v_*} \in \cH^{{s_*}}(A_\rho)$, and ${v_*}$ satisfies the eigenvalue equation $(-\D)^{{s_*}} {v_*}=\l_{*} {v_*}$ in weak sense. Since ${v_*}$ is nonnegative and $ \|{v_*}\|_{L^\infty(A_\rho)}=1$, we then obtain that  $\l_{*}= \lambda_{1,{s_*}}$ is the first  Dirichlet radial eigenvalue of $(-\D)^{{s_*}}$ in $A_\rho$ and ${v_*}= \vp_{1,  s_*}$. It thus follows that for any ${s_*}\in (0,1]$ we have  
\be\label{eq:first-eig-conv}
\vp_{1,s}\to \vp_{1,  s_*}  \quad\textrm{in $C(\ov A_\rho)$ as $s\to {s_*}$.}
\ee
Next, we let, for $s \in (0,1]$, the function $\vp_{2,s} \in \cH^{{s_*}}(A_\rho)$ be defined as the unique radial Dirichlet eigenfunction of $(-\Delta)^s$ corresponding to the eigenvalue $\s_{2}^r(s)$ which satisfies 
\begin{equation}
  \label{eq:assume-nonzero-at-zero}
\|\vp_{2,s}\|_{L^\infty(A_\rho)}=1 \quad \text{and}\quad \psi_{\vp_{2,s}}(\rho)>0 \qquad \text{for all $s \in (0,1]$.}  
\end{equation}
We recall that the uniqueness of $\vp_{2,s}$ is guaranteed by Theorem~\ref{th:-main}(ii). Consider again ${s_*} \in (0,1]$ and a sequence $(s_n)_n \subset (0,1)$ with $s_n\to {s_*}$. Then we have
\begin{equation}
  \label{eq:lambda-upper-semicont}
\lambda_{2,{s_*}} \ge \limsup_{n \in \N}\lambda_{2,s_n} 
\end{equation}
Indeed, if $\eps>0$ is given, we may, by the variational characterization \eqref{eq:sig-kV-intro-V-0} and the density of $C^\infty_c(A_\rho)$ in $\cH^s(A_\rho)$, find a two-dimensional subspace $\cS$ of radial functions in $C^\infty_c(A_\rho)$ with the property that
$$
\sup_{\vp \in \widetilde \cS} [\vp]_s^2 \le \lambda_{2,{s_*}} +\eps, \qquad \text{where $\widetilde \cS:= \{\vp \in \cS\::\: \|\vp\|_{L^2(A_\rho)}=1\}$.}
$$
Applying \eqref{eq:sig-kV-intro-V-0} again, we thus deduce that
$$
\l_{2,s_n} \le \sup_{\vp \in \widetilde \cS}[\vp]_{s_n}^2 = \sup_{\vp \in \widetilde \cS} [\vp]_s^2 + o(1) \le \lambda_{2,{s_*}} +\eps +o(1) \qquad \text{as $n \to \infty.$}
$$
Thus (\ref{eq:lambda-upper-semicont}) follows. Using the regularity estimate given in \cite[Theorem 1.3]{RS-Duke} together with the facts that $\Ds \vp_{2,s_n}=\l_{2,s_n} \vp_{s_n,2}$ in $B$ and $\l_{2,s_n} \le C(N)$, we may now argue as above to see that, up to passing to a subsequence, we have $\l_{2,s_n} \to \lambda_*$ and $\vp_{2,s_n} \to {v_*}$ in $C(\ov {A_\rho})$ for some function ${v_*} \in C(\ov {A_\rho}) \cap \cH^{{s_*}}(A_\rho)$ satisfying $(-\D)^{{s_*}} {v_*}=\l_{*} {v_*}$. 
From this and \cite[Theorem 1.3]{RS-Duke}, we deduce that
$$
\psi_{\vp_{2,s_n}} \to \psi_{v_*} \quad \textrm{ in $C (\ov {A_\rho})$}   \qquad\textrm{ as $n \to \infty$.} 
$$
Hence, by (\ref{eq:assume-nonzero-at-zero}) we have $\|{v_*}\|_{L^\infty(A_\rho)}=1$ and $\psi_{v_*}(\rho)>0$, whereas also 
$$
\int_{A_\rho} {v_*} \vp_{1,  s_*}\,dx = \lim_{n \to \infty}\int_{A_\rho} \vp_{2,s_n} \vp_{1,s_n}\,dx = 0
$$
by \eqref{eq:first-eig-conv}. Hence $v$ is sign changing, which implies that $\lambda_* \ge \lambda_{2,{s_*}}$. On the other hand
$$
\l_{*} = \frac{[{v_*}]_{{s_*}}^2}{\|{v_*}\|_{L^2(A_\rho)}^2} \le \liminf_{n \to \infty}\frac{[\vp_{2,s_n}]_{s_n}^2}{\|\vp_{2,s_n}\|_{L^2(A_\rho)}^2}= \liminf_{n \to \infty}\l_{2,s_n} \le  \limsup_{n \to \infty}\l_{2,s_n} \le \lambda_{2,{s_*}}
$$
by (\ref{eq:lambda-upper-semicont}), so equality holds. Since $\|{v_*}\|_{L^\infty(A_\rho)}=1$ and $\psi_{v_*}(\rho)>0$, it thus follows from Theorem~\ref{th:-main}(ii) that ${v_*} = \vp_{2,  s_*}$. Consequently, we have shown that for any ${s_*}\in (0,1]$ we have  
\be\label{eq:sec-eig-conv}
 {\vp_{2,s}} \to  { \vp_{2,{s_*}}} \quad \text{and} \quad \psi_{\vp_{2,s}} \to \psi_{\vp_{2,{s_*}}} \qquad \textrm{ in $C (\ov {A_\rho})$}   \qquad\textrm{ as $s\to  {s_*}$.} 
\ee
We now recall that $\vp_{2,s}$ changes at most sign twice in the radial variable for all $s \in (0,1)$ by Corollary~\ref{lem-nod-dom-simple-corollary}.  By Lemma \ref{lem-nod-dom-simple-corollary},  we have  $\psi_{\vp_{2,1}}(1) \psi_{\vp_{2,1}}(\rho) <0$. Hence by \eqref{eq:sec-eig-conv} and Lemma \ref{lem-nod-dom-simple-corollary},  there exists $s_0\in (0,1)$ such that $\vp_{2,s}$ changes sign precisely once in the radial variable for all $s\in (s_0,1)$. We define 
 $$
 s_*:=\inf \{s_0\in (0,1]\,:\,  \textrm{ $\vp_{2,s}$ changes sign only once in the radial variable for all $s\in (s_0, 1)$}\}.
$$
The proof finishes once we show that $s_*=0$.   Assume on the contrary that $s_*>0$.
 Then by \eqref{eq:sec-eig-conv} and the definition of $s_*$, $\vp_{2,s_*}$ changes sign only once in the radial variable and thus by   Lemma \ref{lem-nod-dom-simple-corollary}$(ii)$
$$
\psi_{\vp_{2,s_*}}(1) \psi_{\vp_{2,s_*}}(\rho) <0.
$$
On the other hand Lemma \ref{lem-nod-dom-simple-corollary}$(ii)$ implies that  $\psi_{\vp_{2,\t}}(1) \psi_{\vp_{2,\t}}(\rho)\geq 0$ for all $\t\in (0,s_*)$. Hence letting $\t\nearrow s_*$ and using \eqref{eq:sec-eig-conv}, we find that  $ \psi_{\vp_{2,s_*}}(1) \psi_{\vp_{2,s_*}}(\rho)\geq 0$.  This leads to a contradiction. We thus conclude that $s_*=0$, as desired.
\end{proof}

\section*{Data Availability} No datasets were generated or used in the preparation of this manuscript.

\section*{Competing Interests} The authors declare that they have no competing interests.

\section*{AI Usage Statement} No AI tools were used in the preparation, writing and completion of this manuscript.

\end{document}